\documentclass[a4paper,11pt]{article}
\usepackage[T1]{fontenc}
\usepackage[utf8]{inputenc}
\usepackage{lmodern,microtype}
\usepackage[margin=24mm,top=22mm,bottom=20mm]{geometry}
\usepackage{amsmath,amssymb,amsthm,mathtools,enumitem}
\usepackage[hidelinks,pdftitle={Finite bijectivity of term maps and a one-unit gap in dispersion},pdfauthor={Søren Riis}]{hyperref}
\setlist{nosep,leftmargin=*}
\newtheorem{theorem}{Theorem}
\newtheorem{lemma}[theorem]{Lemma}
\newtheorem{proposition}[theorem]{Proposition}
\DeclareMathOperator{\Disp}{Disp}
\DeclareMathOperator{\Sym}{Sym}
\DeclareMathOperator{\im}{im}
\newcommand{\id}{\mathrm{id}}
\newcommand{\Z}{\mathbb Z}
\newcommand{\Q}{\mathbb Q}
\newcommand{\F}{\mathbb F}
\newcommand{\A}{\mathcal A}
\newcommand{\B}{\mathcal B}
\newcommand{\word}[1]{[#1]}
\newcommand{\step}[1]{\par\smallskip\noindent\textbf{#1}\enspace}
\begin{document}
\begin{center}
{\LARGE\bfseries Finite bijectivity of term maps\\[2pt]and a one-unit gap in dispersion\par}
\medskip
{\large S{\o}ren Riis\par}
\smallskip
{\small School of Electronic Engineering and Computer Science, Queen Mary University of London\par}
\end{center}
\begin{abstract}
Given four terms in four variables, can they attain at least \(n^3\)
distinct output tuples on some alphabet of size \(n\ge2\), with one
table for each operation symbol? This is undecidable. Raising the
threshold to \(n^3+1\) gives a deterministic polynomial-time problem.
For every fixed \(d\ge3\) the same separation holds at \(n^d\) and
\(n^d+1\) for \(d+1\) terms in \(d+1\) variables, even when every
variable occurs in every term. Both classifications persist if success
is required at infinitely many sizes or at every sufficiently large
size. A minimum-cut computation decides whether the dispersion can
exceed \(n^d\), whereas deciding whether it can reach \(n^d\) is
undecidable. The reduction uses the undecidability of finite
bijectivity, which we prove for three terms in three variables over
a fixed signature of one constant and three binary operations. A collision argument forces pointwise identities and
encodes survival of a word in a finite quotient of a fixed group.
\end{abstract}

\noindent{\small\emph{2020 Mathematics Subject Classification.}
03D35 (primary), 03D15, 03C13, 08A40, 20F10 (secondary).\par}
\noindent{\small\emph{Key words and phrases.}
Undecidability, term coding, dispersion, finite algebras, finite quotients of groups.\par}

\section{Introduction}

How much can one extra output change a decision problem?
Consider four expressions in four variables. Replace each operation
symbol by a table on an \(n\)-element set, using the same table at
every occurrence of that symbol. Count the distinct quadruples
obtained as the inputs run through all \(n^4\) possibilities.
We compare two targets for this count, \(n^3\) and \(n^3+1\).
At any specified size one can search all tables. The question is
whether some size \(n\ge2\) works.

More generally, let \(T=(t_1,\ldots,t_r)\) be a tuple of terms in
\(k\) listed variables over a finite signature. An interpretation
\(\A\) on a finite set \(A\) assigns a total operation of the prescribed arity to each
operation symbol and a point to each constant. It gives a map
\(T^\A\colon A^k\to A^r\). We call the tuple \emph{ordinary} to
emphasise that all inputs are allowed, even if some variables are
unused. Its \emph{dispersion} at size \(n\) is
\[
 \Disp_n(T)=\max_{\A:\,|A|=n}|\im T^\A|.
\]
Write \(\Sigma\) for the signature consisting of one constant \(o\)
and three binary symbols \(D,G,H\).

\begin{theorem}[The one-unit gap]\label{thm:gap}
Fix an integer \(d\ge3\). Given an ordinary term tuple \(T\), the following
problems have the indicated complexities.
\[
\begin{array}{l@{\qquad}l}
 \exists n\ge2\quad \Disp_n(T)\ge n^d
      &\text{undecidable},\\[2pt]
 \exists n\ge2\quad \Disp_n(T)\ge n^d+1
      &\text{decidable in deterministic polynomial time}.
\end{array}
\]
The same classifications hold for \emph{infinitely many} \(n\)
and for \emph{every sufficiently large} \(n\) in place of
\emph{some} \(n\ge2\). In all three cases they hold even for
\(d+1\) terms in \(d+1\) variables over \(\Sigma\) with every
variable occurring in every term.
\end{theorem}

The interpretation may vary with \(n\). The occurrence condition is
syntactic. The extra unit counts one more distinct value of the whole
tuple, with the number of coordinates unchanged.

A witness with \(M\) outputs on \(n\) points gives \(M^j\) outputs
on \(n^j\) points for each \(j\ge1\) by taking direct powers, since
the \(j\) input tuples can be chosen independently. Both
\(M\ge n^d\) and \(M>n^d\) are preserved under powers. Thus for
either target, success at some size \(n\ge2\) is equivalent to
success at infinitely many sizes. The assertion for all sufficiently
large sizes needs a further argument.

\step{Why exceeding \(n^d\) is easier.}
The minimum term cut \(\rho\), computable by max-flow, gives the upper
bound \(n^\rho\) on dispersion and a lower bound of the same order
for large \(n\) \cite{RG,TC}. Thus \(\rho>d\) suffices for
\(n^d+1\) outputs at all large sizes, and \(\rho\le d\) rules them
out at every size. At \(\rho=d\), reaching \(n^d\) means attaining the cut
bound itself. This is where undecidability enters.

\step{Finite bijectivity.}
For a \emph{square term matrix}, a tuple of \(k\) terms in \(k\) variables, attaining \(n^k\) outputs
means that the term map permutes \(A^k\). For example, consider
\begin{equation}\label{eq:ex}
 t_1=f(x,y),\qquad t_2=f(y,z),\qquad t_3=f(x,z).
\end{equation}
Addition modulo \(3\) works, since \(t_1-t_2+t_3=2x\) recovers
\(x\) and hence \(y,z\). With subtraction modulo \(n\) the outputs
satisfy \(t_3=t_1+t_2\), so the map cannot be onto for \(n\ge2\).

\begin{theorem}[Finite bijectivity]\label{thm:main}
For every fixed \(k\ge3\), given \(k\) terms \(t_1,\ldots,t_k\)
over \(\Sigma\) in \(k\) listed variables, it is undecidable whether
there exists a finite \(\Sigma\)-algebra \(\A\) with \(|A|\ge2\)
such that \(T^\A\) is bijective.
Equivalently, it is undecidable whether the identities
\begin{equation*}\tag{\(\ast\)}\label{eq:ids}
 h_i(t_1,\ldots,t_k)\approx x_i\qquad(1\le i\le k)
\end{equation*}
have a finite model of size at least two, where \(h_1,\ldots,h_k\) are fresh
\(k\)-ary operation symbols.
\end{theorem}

Indeed, the \emph{decoders} \(h_i\) give a left inverse on the
whole cube. Injectivity then implies bijectivity, and conversely
the inverse supplies the unique expansion. This is the finite
one-sided version of \cite[Remark~6.2]{TC}. For a fixed square tuple,
the finite algebras on which it is bijective, including the singleton,
form a pseudovariety. Injectivity passes to subalgebras, surjectivity
passes to homomorphic images, and both pass to finite products.

\step{Background.}
Trakhtenbrot~\cite{Tr} proved undecidability of finite satisfiability
for first-order sentences. McKenzie~\cite{McK} proved undecidability
of finite nontrivial satisfiability for a single identity in one
binary operation. Neither result supplies a reduction to the special
form~\eqref{eq:ids}, in which the only requirement is that one common
tuple admit a left inverse.

The finite square term matrix problem arose in term coding.
Section~7 of \cite{early} proposed deriving a one-unit gap from
undecidability of finite bijectivity. An earlier proof sketch of
undecidability was withdrawn \cite[Remark~7.1]{TC}. The question for \(k=3\)
was posed explicitly in \cite[Problem~6.1]{TC}.
The gap in \cite[Theorem~1.1]{oneunit} compares \(n^d-n^{d-1}\)
and \(n^d-n^{d-1}+1\) for fixed \(d\ge2\) on inputs restricted by
disequalities. Theorem~\ref{thm:gap} gives the gap at a pure power
on the full cube for \(d\ge3\).

For \(k=1\), occurrence of the variable suffices at every size
\cite[Corollary~7.1]{TC}. Order the alphabet, interpret every constant
as its least element and each positive-arity operation as maximum.
A term containing \(x\) then evaluates to \(x\), whereas a ground
term is constant. For two terms in two variables I know of no
decision procedure or undecidability proof for the general problem
\cite[Remark~6.5 and \S7.1]{TC}. For affine interpretations over
finite vector spaces, even with the field and dimension allowed to
vary, Proposition~\ref{prop:linear} gives a polynomial-time algorithm.

\step{The reduction.}
Bridson and Wilton \cite[Theorem~2.1]{BW} extract the following
result from Slobodskoi's proof of undecidability of the universal
theory of finite groups~\cite{Sl}. There is a fixed finite presentation
\(P=\langle g_1,\ldots,g_m\mid r_1,\ldots,r_\ell\rangle\)
for which it is undecidable whether an input word \(w\) has
nonidentity image in some finite quotient. We say that such a word
\emph{survives}, and write \(P\) for the group too. We construct a
triple \(T_w\) over \(\Sigma\) with
\begin{equation}\label{eq:equiv}
 \exists\,\A\text{ finite},\ |A|\ge2,\ T_w^\A\text{ bijective}
 \quad\Longleftrightarrow\quad w\text{ survives in a finite quotient of }P.
\end{equation}
The triple is a composite of simpler triples called \emph{tests},
with the outputs of each test substituted into the next.
An interpretation \emph{passes} a test if its map \(A^3\to A^3\)
is bijective. On a finite cube the composite is bijective exactly
when every test passes.

A test that copies two inputs and passes the third through a row of
a table can force that row to be onto. Several rows can be onto,
leaving the row index undetermined \cite[\S7.4]{TC}. The marker
lemma in Section~\ref{sec:force} confines one value to a single row
by exhibiting a collision if it occurs elsewhere. Every row required
to be onto must now have that index. A column test turns equality of
indices into a pointwise identity. Section~\ref{sec:reduction} uses
these identities to impose the relators and shows that a surviving
word gives witnesses at every sufficiently large size.
Section~\ref{sec:gap} deduces Theorem~\ref{thm:gap}.

\section{How bijectivity forces an equation}\label{sec:force}
We want to enforce the group relations through bijectivity. On a finite set \(A\), our test for a unary term \(t\) will pass exactly when \(t(x)=x\) for every \(x\in A\), once the preliminary tests below pass. This lets us make two letter maps inverses by testing their compositions in both orders, and impose each relator by testing the composition of its letters.

Fix an interpretation on a finite set \(A\), \(|A|\ge2\). Write \(o\) for its chosen point and \(D,G\) for its binary tables. \emph{Row} \(z\) of \(G\) is \(s\mapsto G(z,s)\). \emph{Column} \(j\) of \(D\) is \(i\mapsto D(i,j)\).

Put \(L_{a,z}(s)=D(a,G(z,s))\) and \(U_a=L_{a,o}\), with powers denoting repeated application. The first two tests on \(A^3\) are
\begin{align}
 C(i,j,k)&=(j,D(i,j),k),\label{eq:col}\\
 M(a,u,z)&=\bigl(a,U_u^2(y),U_u^2(L_{u,z}(y))\bigr),
       &y&=L_{a,z}^2(U_a(o)).\label{eq:mark}
\end{align}
The \emph{column test} \(C\) copies \(j,k\), so it passes exactly when every column of \(D\) is a permutation. The \emph{marker test} \(M\) starts from \(U_a(o)=D(a,G(o,o))\). We call \(G(o,o)\) the \emph{marker}.

\begin{lemma}[Marker lemma]\label{lem:marker}
If both \(C^\A\) and \(M^\A\) are bijections of \(A^3\), then each column \(D^\A(-,j)\) is a permutation of \(A\) and the marker \(G^\A(o^\A,o^\A)\) occurs only in row \(o^\A\) of \(G^\A\). Hence every surjective row of \(G^\A\) has index \(o^\A\).
\end{lemma}
If another row contains the marker, it can imitate row \(o\) and cause a collision.
\begin{proof}
Suppose \(G(c,s)=G(o,o)\) with \(c\ne o\). Since \(C\) makes each column a permutation, choose \(a\) with \(U_a(o)=D(a,G(o,o))=s\). Then \(L_{a,c}(s)=D(a,G(c,s))=s\). Put \(h=U_a^2(s)\) and choose \(v\) with \(U_v(h)=D(v,G(o,h))=h\), again by column surjectivity. Two inputs of \eqref{eq:mark} now give the same output.
\[
\begin{array}{@{}l@{\qquad}l@{\qquad}l@{}}
 \text{input} & \text{value of } y & \text{output of } M\\ \hline
 (a,a,c) & L_{a,c}^2(s)=s & \bigl(a,\,U_a^2(s),\,U_a^2(L_{a,c}(s))\bigr)=(a,h,h)\rule{0pt}{2.6ex}\\
 (a,v,o) & U_a^2(s)=h & \bigl(a,\,U_v^2(h),\,U_v^3(h)\bigr)=(a,h,h)
\end{array}
\]
The third input coordinates \(c\) and \(o\) differ, contradicting injectivity of \(M\). Finally, a surjective row contains every value, in particular the marker.
\end{proof}

The \emph{row test} for a unary term \(t\) and the \emph{word test} for a ground term \(b\) are
\[
\begin{aligned}
 R_t(x,v,z)&=(x,G(D(t(x),x),v),z),\\
 E_b(v,s,z)&=(D(G(o,v),s),D(G(b,v),s),z).
\end{aligned}
\]
Here \(R_{\id}\) uses \(t(x)=x\). The formulas also apply to any map \(t\colon A\to A\) and point \(b\in A\).

\step{What the base tests force.} Suppose \(C,M,R_{\id}\) are bijective for fixed tables.
\begin{enumerate}
\item Each column of \(D\) permutes \(A\), and \(D(y,x)=o\) exactly when \(y=x\).
\item Row \(o\) of \(G\) permutes \(A\), and no other row contains \(G(o,o)\). In particular, row \(o\) is the only surjective row.
\end{enumerate}
Indeed, fixing \(x,z\) in \(R_{\id}\) shows that row \(D(x,x)\) of \(G\) is onto. Lemma~\ref{lem:marker} gives \(D(x,x)=o\) and excludes the marker from every other row. Column injectivity makes \(x\) the unique solution of \(D(y,x)=o\).

For these \emph{fixed} tables, \(R_t\) is bijective precisely when row \(D(t(x),x)\) is a permutation for every \(x\). By properties 1 and 2 this holds exactly when \(t\) fixes every point.
\begin{equation}\label{eq:force}
                R_t^\A \text{ is bijective}\quad\Longleftrightarrow\quad t^\A=\id_A .
\end{equation}
Bijectivity of \(E_b\) requires \(b\ne o\), since otherwise its first two outputs agree. Even when the base tests pass, \(b\ne o\) can leave collisions in \(E_b\). Properties 1 and 2 alone can also leave collisions in \(M\).

\step{When the tables may be chosen.} Fix a finite pointed set \((A,o)\) with \(|A|\ge2\), maps \(t_1,\ldots,t_r\colon A\to A\), and \(b\in A\). If the \(t_i\) and \(b\) come from terms in \(H,o\), first fix \(H,o\). This determines the maps and the point, leaving only \(D,G\) to be chosen. There exist \(D,G\) on this same set making \(C,M,R_{\id},R_{t_1},\ldots,R_{t_r},E_b\) all bijective if and only if every \(t_i=\id_A\) and \(b\ne o\).

Necessity was proved above. For sufficiency, one pair of tables works for \emph{every} such list and every \(b\ne o\). Write \(n=|A|\), label \(A\) by \(\Z/n\Z\) with \(o=0\), and set
\[
 D(i,j)=i-j,\qquad G(0,s)=-s,\qquad G(z,s)=-z\quad(z\ne0).
\]
These formulas specify tables. No arithmetic is assumed of an arbitrary interpretation. The columns of \(D\) are permutations, and \(D(x,x)=0\), so \(C\) passes and all the required row tests send \((x,v,z)\) to \((x,-v,z)\).

To check \(M\), note that \(L_{a,0}(s)=a+s\) and \(L_{a,z}(s)=a+z\) for \(z\ne0\). Its last two outputs \((X,Y)\) are \((2u+3a,3u+3a)\) if \(z=0\) and \((2u+a+z,3u+z)\) otherwise. Recover \(z=3X-2Y-3a\), then \(u=Y-X\) if \(z=0\) and \(u=Y-X+a\) otherwise. For \(E_b\), with \(\beta\ne0\) the label of \(b\), the outputs \(X=-v-s,\ Y=-\beta-s\) determine \(s=-\beta-Y\) and \(v=-X-s\). Neither inverse requires division.

\section{From a group word to three terms}\label{sec:reduction}
Number the signed letters of \(P\) as \(\lambda_1,\ldots,\lambda_{2m}\). The single symbol \(H\) provides a unary term for each of them. The ground term \(c_j\) is a \emph{tag} selecting the row of \(H\) that acts as \(\lambda_j\). Set
\[
 c_0=o,\quad c_j=H(o,c_{j-1})\quad(1\le j\le2m),\qquad S_{\lambda_j}(x)=H(c_j,x).
\]
For a word \(v=\lambda_{i_1}\cdots\lambda_{i_s}\), let \(\word v=S_{\lambda_{i_1}}\circ\cdots\circ S_{\lambda_{i_s}}\), so the rightmost letter acts first and the empty word gives the identity. Let \(T_w\) be the composite of \(C\), \(M\), \(R_{\id}\), the row tests \(R_t\) enforcing
\begin{equation}\label{eq:laws}
 S_{g_i}S_{g_i^{-1}}(x)=x=S_{g_i^{-1}}S_{g_i}(x)
       \quad(1\le i\le m),\qquad
 \word{r_j}(x)=x\quad(1\le j\le\ell),
\end{equation}
and \(E_b\) with \(b=\word w(o)\). The terms in \eqref{eq:laws} and the ground term \(b\) involve only \(H,o\).

\begin{proof}[Proof of \eqref{eq:equiv} and Theorem~\ref{thm:main}]
\textbf{From a bijection to a quotient.}
Let \(\A\) be any interpretation on a finite \(A\), \(|A|\ge2\), with \(T_w^\A\) bijective. Each factor is bijective, so \eqref{eq:force} gives every identity in \eqref{eq:laws} as an equality of maps on \(A\). Thus \(S_{g_i}^\A\) and \(S_{g_i^{-1}}^\A\) are inverse permutations of \(A\), and each relator, read as a product of these permutations, is the identity. Hence \(g_i\mapsto S_{g_i}^\A\) defines a homomorphism \(\phi\colon P\to\Sym(A)\), with \(\phi(v)=\word v^\A\) for every word \(v\). The word test gives \(\phi(w)(o^\A)=b^\A\ne o^\A\), so the finite image group \(\phi(P)\) is a quotient in which \(w\) survives.

No group law on \(A\) is needed. The tables \(D,G\) certify the identities and the moved point. The quotient is the group generated by the letter permutations from \(H\), under composition. Distinct letters may induce the same permutation.

\step{From a quotient to a bijection.}
Let \(K\) be a finite quotient of \(P\) with \(\bar w\ne1\), bars denoting images in \(K\). To give each signed letter its own row of \(H\), take \(A=K\times\{0,\ldots,2m\}\) and \(o^{\A}=(1,0)\). For \(1\le j\le2m\) specify the following entries, leaving the rest arbitrary:
\[
 H^{\A}\bigl(o^{\A},(1,j-1)\bigr)=(1,j),\qquad
 H^{\A}\bigl((1,j),(h,t)\bigr)=(\bar\lambda_j h,t).
\]
The first rule makes row \(o^\A\) step through the tags, \(c_j^{\A}=(1,j)\). By the second, the row at tag \((1,j)\) multiplies the \(K\)-coordinate on the left by \(\bar\lambda_j\), so \(\word v^\A(h,t)=(\bar v h,t)\) for every word \(v\). Hence \eqref{eq:laws} holds and \(b^{\A}=(\bar w,0)\ne o^{\A}\).

Applying Section~\ref{sec:force} to the identity maps in \eqref{eq:laws} and the point \(b\ne o\) gives \(D,G\) on the same \(A\), keeping \(H,o\) fixed. Thus \(T_w^\A\) is bijective and \(|A|=(2m+1)|K|\ge2\). The construction is effective, so \eqref{eq:equiv} proves the case \(k=3\). For \(k>3\), carry the remaining coordinates unchanged.
\end{proof}

\pagebreak[4]
\step{Witnesses at all sufficiently large sizes.}
The construction admits a useful variation. If \(w\) survives in
\(K\), then for every
\[
 n\ge\max\{|K|,2m+1\}
\]
there is an \(n\)-element witness with the modular tables of
Section~\ref{sec:force}. Indeed, extend the left regular action of
\(K\) by \(n-|K|\) fixed points, and let \(P\) act through the
quotient. Take \(o\) to be the identity in the regular orbit.
Choose distinct \(a_1,\ldots,a_{2m}\) different from \(o\), put
\(a_0=o\), and prescribe
\[
 H(o,a_{j-1})=a_j,\qquad H(a_j,x)=\lambda_j\cdot x
       \qquad(1\le j\le 2m,\ x\in A).
\]
The tags may belong to the regular orbit. Only their distinctness
from each other and from \(o\) is needed for the prescriptions to
be compatible. Fill the remaining entries arbitrarily.
The action satisfies~\eqref{eq:laws} and moves \(o\) under \(w\).
The modular construction therefore applies on this same set.
By~\eqref{eq:equiv}, the set of witness sizes \(n\ge2\) for \(T_w\)
is either empty or cofinite, and it is undecidable which.

\step{Example on three points.}
Take \(P=\langle g\mid g^2=1\rangle\) and \(w=g\). The three maps in the identity list \eqref{eq:laws} and the point in the word test are
\[
 t_1=S_g\circ S_{g^{-1}},\qquad t_2=S_{g^{-1}}\circ S_g,\qquad
 t_3=S_g^2,\qquad b=S_g(o).
\]
In every three-point interpretation passing \(T_g\), all three maps are the identity and \(b\ne o\). Thus \(S_g\) is an involution moving \(o\), hence a transposition, and \(S_{g^{-1}}=S_g\).

For a concrete witness, take \(A=\{0,1,2\}\), \(o^\A=0\) and the following tables.
\[
 \begin{array}{c|ccc}
 D^\A & 0&1&2\\ \hline
 0&0&1&2\\
 1&2&0&1\\
 2&1&2&0
 \end{array}
 \qquad\qquad
 \begin{array}{c|ccc}
 G^\A & 0&1&2\\ \hline
 0&\fbox{0}&1&2\\
 1&1&1&1\\
 2&2&2&2
 \end{array}
 \qquad\qquad
 \begin{array}{c|ccc}
 H^\A & 0&1&2\\ \hline
 0&1&2&0\\
 1&1&0&2\\
 2&1&0&2
 \end{array}
\]
The first argument selects the row. Here \(D(i,j)=j-i\) modulo three. Each column is a permutation with zero exactly on the diagonal. The boxed marker occurs only in row \(0\) of \(G\), which is the identity permutation. Thus properties 1 and 2 of Section~\ref{sec:force} hold. The tags are \(c_1=H(0,0)=1\) and \(c_2=H(0,1)=2\). Both tagged rows are \(\tau=(0\,1)\). Hence \(t_1=t_2=t_3=\tau^2=\id_A\), \(b=1\), and \(R_{\id},R_{t_1},R_{t_2},R_{t_3}\) all act as the identity.

For these particular tables \(M(a,u,z)=(a,u,0)\) if \(z=0\), and \(M(a,u,z)=(a,u-a+z,z)\) otherwise. Also \(E_1(v,s,z)=(s-v,s-1,z)\). Both maps are bijective, so \(T_g\) permutes the \(27\) inputs. With the same \(H,o\), the modular pair from Section~\ref{sec:force} also passes the very same list of tests.

Both pairs satisfy properties 1 and 2. With \(H,o\) fixed, both give the same quotient \(\{\id,\tau\}\) under composition of the letter permutations. The term \(x\oplus y=D(x,D(o,y))\) gives \(x+y\) for the modular pair of Section~\ref{sec:force}. For the displayed tables it gives \(y-x\), and associativity fails since \((1\oplus0)\oplus0=1\) while \(1\oplus(0\oplus0)=2\).

\section{The one-unit dispersion gap}\label{sec:gap}

A triple on three inputs can never attain \(n^3+1\) outputs. Four
coordinates allow both targets in the opening example. In that example, the
dispersion can exceed \(n^3\) for some \(n\) exactly when the graph
of subterms admits four vertex-disjoint paths from inputs to outputs.

\begin{proof}[Proof of Theorem~\ref{thm:gap}]
\textbf{Exceeding \(n^d\).}
The empty tuple has image size one, so assume \(T\) is nonempty.
Form the directed graph of the distinct subterms of \(T\), including
all listed input variables. Draw edges from the immediate arguments
of a term to the term. Let \(s\) be the number of vertices and let
\(\rho\) be the minimum size of a set meeting every path from an
input to an output, including paths of length zero. The cut may
contain inputs and outputs. We recall the term-cut bounds
\cite[Theorem~5.5]{TC}, based on the routing argument of \cite{RG}.
\begin{equation}\label{eq:cut}
 \Disp_n(T)\le n^\rho\quad(n\ge2),\qquad
 \Disp_{sb}(T)\ge b^\rho\quad(b\ge2).
\end{equation}

The cut values determine all outputs since tracing arguments back to
the cut leaves no free input. For the lower bound take \(\rho\)
vertex-disjoint input-to-output paths by Menger's theorem. Use the
alphabet of pairs \((u,a)\) with \(u\) a vertex and \(1\le a\le b\).
Tag each input by its own vertex. Given argument tags \(u_1,\ldots,u_j\),
let \(f\) return the tag \(u=f(u_1,\ldots,u_j)\) whenever this is a vertex.
If \(u\) lies on a chosen path, copy the second coordinate from the least
argument position tagged by its predecessor. Repeated arguments agree
on tagged evaluations. Off the paths, including at constants, use \(1\)
as second coordinate. Fill unused entries arbitrarily. This gives one
table per symbol. By induction each term has its own tag and the
\(\rho\) terminal vertices recover the independently chosen initial
values, proving~\eqref{eq:cut}.

If \(\rho\le d\), dispersion cannot exceed \(n^d\). Otherwise put
\(b=\lfloor n/s\rfloor\). Extending the tables on \(sb\) points
arbitrarily to \(n\) points gives, for all sufficiently large \(n\),
\[
 \Disp_n(T)\ge b^\rho\ge \bigl(n/(2s)\bigr)^{d+1}>n^d.
\]
Thus \(\rho\ge d+1\) is the criterion for all three quantifiers.
The graph has polynomial size. Compute \(\rho\) by max-flow, splitting
each vertex into two joined by a unit-capacity edge and giving all
other edges, including those incident with the new source and sink,
capacity \(s+1\) \cite[\S5.5]{TC}.

\step{Reaching \(n^d\).}
First allow unused variables. Pad the triple from
Section~\ref{sec:reduction} to obtain
\[
 U_w(\mathbf x,\mathbf y,z)=(T_w(\mathbf x),\mathbf y,o),
 \qquad \mathbf x\in A^3,\quad \mathbf y\in A^{d-3},\quad z\in A.
\]
For each interpretation the image is a product. Hence
\begin{equation}\label{eq:pad}
 \Disp_n(U_w)=n^{d-3}\Disp_n(T_w)\le n^d .
\end{equation}
Equality holds exactly when \(T_w\) admits a bijective
interpretation at size \(n\). If \(w\) dies in every finite quotient,
equality is impossible for every \(n\ge2\). If \(w\) survives,
Section~\ref{sec:reduction} gives equality at every sufficiently
large size. Thus each of the three questions decides survival.

\step{Every variable in every term.}
We remove the unused input and the constant output. On inputs \(x_1,\ldots,x_d,z\) put
\[
 q_0=z,\qquad q_i=D(q_{i-1},x_i),\qquad p_i=D(x_i,q_d)
 \qquad(1\le i\le d).
\]
Define the output terms by
\[
 (y_1,\ldots,y_d)=(T_w(p_1,p_2,p_3),p_4,\ldots,p_d),
 \qquad e_1=y_1,\quad e_i=D(e_{i-1},y_i)\quad(2\le i\le d).
\]
The list after \(T_w\) is empty when \(d=3\). Our new tuple is
\(V_w=(y_1,\ldots,y_d,e_d)\). Every \(p_i\) contains every variable,
and each component of \(T_w\) contains an input variable by
construction. Hence every output term of \(V_w\) contains every
variable.

For arbitrary tables the first three coordinates lie in \(\im T_w^\A\).
The next \(d-3\) take at most \(n^{d-3}\) values together, and the
last is determined by the first \(d\). Thus
\[
 |\im V_w^\A|\le n^{d-3}|\im T_w^\A|\le n^d.
\]
Attaining the target still forces bijectivity of \(T_w^\A\).

Conversely, if \(w\) survives, take the modular witnesses of
Section~\ref{sec:reduction} for all sufficiently large \(n\).
In each witness the same subtraction table \(D(i,j)=i-j\) modulo
\(n\) serves in \(T_w\), in the change of variables and in the final
coordinate. The map from the inputs to
\((p_1,\ldots,p_d,q_d)\) is bijective. Recover \(x_i=p_i+q_d\)
and then \(z=q_d+\sum_i x_i\). Thus the \(p_i\) range over \(A^d\),
and bijectivity of \(T_w^\A\) gives all \(n^d\) values of
\((y_1,\ldots,y_d)\). In fact any \(d\) coordinates of \(V_w\)
determine the whole output tuple, since
\(e_d=y_1-y_2-\cdots-y_d\).

Thus for this single tuple \(V_w\), survival gives
\(\Disp_n(V_w)=n^d\) for every sufficiently large \(n\), while
failure of survival gives \(\Disp_n(V_w)<n^d\) for every \(n\ge2\).
This proves all three undecidability assertions with the occurrence
restriction. The minimum-cut algorithm still decides whether dispersion
can exceed \(n^d\). The tuple \((p_1,\ldots,p_d,q_d)\) itself attains
\(n^{d+1}\) outputs under modular subtraction.
\end{proof}

\step{The boundary case.}
Even under the promise \(\rho=d\), deciding whether dispersion can
reach \(n^d\) is undecidable for each of the three size quantifiers. Indeed, a decision procedure
for this case would extend to all tuples by computing \(\rho\).
Below \(d\) the answer is always no, and above \(d\) it is always yes.
Thus deciding whether the cut bound is attained accounts for the
entire difference between the two thresholds.

\section{The matrix-affine comparison}\label{sec:linear}
Let the alphabet be \(V=\F_q^m\), where the finite field \(\F_q\) and \(m\ge1\) may vary. Interpret each symbol \(f\) of arity \(r\) by
\[
 f(v_1,\ldots,v_r)=c_f+\sum_{j=1}^r A_{f,j}v_j,
 \qquad A_{f,j}\in M_m(\F_q),\quad c_f\in V.
\]
The induced term map is affine. Its translation has no effect on bijectivity, so we may set all the \(c_f\) and the named constants to zero. When \(m=1\), the determinant of its linear part is an integer polynomial in one scalar parameter per argument of each symbol. A nonzero polynomial has a nonzero integer evaluation, which remains nonzero modulo a suitable prime. This gives the scalar criterion of \cite[Corollary~7.4(c)]{TC}. The following argument settles the matrix case discussed in \cite[Section~7.3]{TC}.

\begin{proposition}\label{prop:linear}
It is decidable in deterministic polynomial time whether a square term matrix admits a bijective affine interpretation over some finite vector space.
\end{proposition}
\begin{proof}
Introduce a vector unknown \(u_s\) for each distinct subterm \(s\) and each listed input. For a subterm \(s=f(s_1,\ldots,s_r)\) impose \(u_s-\sum_j A_{f,j}u_{s_j}=0\), with \(u_s=0\) for a constant. Add \(u_{t_i}=0\) for each of the \(k\) outputs. There is one equation per non-input subterm and \(k\) output equations for the \(k\) inputs, giving a square system. In subterm order, the input values uniquely determine the other unknowns. Thus this system has trivial kernel exactly when the term map is invertible. At block size \(h\) the coefficient matrix is \(L(X)=L_0\otimes I_h+\sum_i L_i\otimes X_i\), with integer coefficient matrices \(L_i\) and one \(h\times h\) parameter \(X_i\) for each pair \((f,j)\).

At any fixed block size, the determinant is an integer polynomial in the block entries. A nonzero evaluation over a finite field makes this polynomial nonzero over \(\Q\), so there is a rational evaluation with nonzero determinant. Conversely, an invertible rational evaluation reduces to an invertible evaluation over \(\F_p\) by choosing a prime that avoids the denominators of the entries and the numerator of the determinant. It remains to decide whether \(L\) has an invertible rational matrix evaluation of any size.

Let \(\B\) be the rational span of the \(L_i\), including \(L_0\). Ivanyos, Qiao and Subrahmanyam \cite[Theorem~1.5]{IQS} compute its noncommutative rank in polynomial time, with certificates. A rational basis of \(\B\) is obtained by elimination. At full rank the algorithm constructs an invertible matrix in a square blow-up, of the form \(\sum_{i\ge0}L_i\otimes B_i\). Otherwise it produces a subspace \(U\) with \(\dim\B(U)<\dim U\), where \(\B(U)\) is the span of the images of \(U\) under matrices in \(\B\). Every block matrix in a blow-up maps \(U\otimes\Q^h\) into the smaller space \(\B(U)\otimes\Q^h\), so it is singular.

In the full-rank case we can arrange for \(B_0\) to be invertible at the same block size. The product of the blow-up determinant and \(\det B_0\) is a nonzero polynomial over \(\Q\). Right multiplication by \(I\otimes B_0^{-1}\) gives an evaluation of \(L\) at \(X_i=B_iB_0^{-1}\). Conversely, an invertible evaluation of \(L\) gives one in the blow-up by taking \(B_0=I\). The pencil has polynomial size in the input, which proves the claim.
\end{proof}

In every bijective interpretation of \(T_w\) on at least two points,
the marker lemma and \(R_{\id}\) force exactly one row of \(G\) to
be onto. The rows of an affine table are translates of each other.
Thus no \(T_w\) admits a bijective affine interpretation on a nontrivial space.

\section{Formal verification and supporting material}\label{sec:lean}

The Lean~4.26.0 formalisation verifies the three-term construction,
the marker argument, both directions of~\eqref{eq:equiv} and the
padding argument for~\eqref{eq:pad}. The original archive~\cite{archive}
contains the sources, build records, a tutorial and an earlier version of this paper.

Version~1.1.0 of the Lean verification package extends these
proofs to all three size quantifiers and to the requirement that every
variable occur in every term. It verifies the modular witnesses, the
syntactic occurrence condition and the maximum-image argument for
\(V_w\). It also derives the criterion for exceeding \(n^d\) from
the bounds in~\eqref{eq:cut}.

The finite-group undecidability theorem, the computability and
complexity arguments, the term-cut bounds and the max-flow algorithm
remain external. The formalisation does not cover the extension of
Theorem~\ref{thm:main} to \(k>3\) or Proposition~\ref{prop:linear}.

\section*{Acknowledgements}
\emph{Use of AI tools.}
I used GPT-6.2 Astra and Claude Fable~5.2 interactively in developing
the arguments, including the search for the marker construction in
Section~\ref{sec:force}, and in preparing the exposition.
GPT-6.2 Astra assisted with the Lean formalisation. Claude Fable~5.2
assisted with the finite-model presentation. OpenAI Codex (GPT-6)
assisted with checking, drafting and revising the manuscript,
proposed the extensions to other size quantifiers and to terms
containing every variable, and developed their proofs in
Sections~\ref{sec:reduction} and~\ref{sec:gap}.
OpenAI Codex (GPT-6) also developed and checked the extensions to the
Lean formalisation and the accompanying axiom audit.
I take responsibility for the results and the text.

\end{document}